\documentclass[a4paper,12pt]{article}
\usepackage{iftex}
\ifPDFTeX
  \usepackage[ansinew]{inputenc}
\fi
\usepackage{amsfonts}
\usepackage{latexsym}
\usepackage{amsmath}
\usepackage{amssymb}
\usepackage{graphicx}
\usepackage{color}
\usepackage[hidelinks]{hyperref}
\newcommand{\R}{\mathbb{R}}
\newcommand{\Q}{\mathbb{Q}}
\newcommand{\E}{\mathcal{E}}

\newcommand{\C}{\mathbb{C}}
\newcommand{\N}{\mathbb{N}}
\newcommand{\Z}{\mathbb{Z}}

\newcommand{\D}{\mathbb{D}}

\newtheorem{defin}{Definition}[section]

\newtheorem{theorem}[defin]{Theorem}
\newtheorem{exa}{Example}[section]
\newenvironment{example}{\begin{exa}\rm}{\end{exa}}
\newtheorem{exas}{Examples}

\newtheorem{lemma}[defin]{Lemma}
\newtheorem{proposition}[defin]{Proposition}

\newtheorem{corollary}[defin]{Corollary}
\newenvironment{proof}
{\noindent{\it Proof.}}{\hfill $\Box$\par\vspace{2.5mm}}
\newtheorem{remark}[defin]{Remark}

\numberwithin{equation}{section}

\title{On Common Zeros of Real-Rooted Exponential Sums via Lee--Yang Polynomials}
\vspace{0.5cm}

\author{Zhi-Tao Wen\footnote{Wen is supported  by the National Natural Science Foundation of China (No.~12471076)} and Qing-Ye Yao\footnote{Yao is the corresponding author} }
\date{}

\begin{document}
\maketitle

\begin{abstract}

In this paper, we investigate the common zeros of real-rooted exponential sums by using Lee-Yang polynomials. We show that if a real-rooted exponential sum $f$ with constant multipliers and the pairwise distinct frequencies $w_j\in\C~(1\leq j\leq m)$, comprising $m$ exponential terms, satisfies
   $$
    m< 2\dim_{\Q}\operatorname{span}_{\Q}\{w_2-w_1,\dots,w_m-w_1\}+1,
    $$
 then $f$ and its derivative $f'$ have at most one common zero. Moreover, if such a common zero exists, it is a zero of $f$ of multiplicity exactly two.
 In order to prove the main theorem, we give criteria for exponential sums with only real zeros and criteria for exponential sums with only real simple zeros.
 This main theorem above gives a partial solution to Shapiro's conjecture.


\medskip
\noindent
\textbf{2020MSC}: 30C15, 30D15
\end{abstract}

\section{Introduction}
A nonconstant multivariate polynomial $P: \C^n\to\C$ is called a \emph{Lee-Yang polynomial} if
it has no zeros in either $\D^n$ which is the product of the open disc $\D:=\{z : |z|<1\}$, or $\Omega^n$ which is the product of the open domain $\Omega:=\{z: |z|>1\}$, see \cite{Ruelle2010}.
In particular, if $z_1=z_2=\cdots=z_n$, then zeros of $P(z)$ are on the unit circle $|z|=1$.
For any Lee-Yang polynomial $P(z_1,\ldots,z_n)=\sum_\alpha c_\alpha z_1^{\alpha_1}\cdots z_n^{\alpha_n}$ and vector $w=(w_1,\ldots,w_n)$ in $\R_{>0}^n$, the univariate exponential sum
    $$
    f(z)=P(e^{iwz})=P(e^{iw_1z},\ldots,e^{iw_nz})
    $$
has only real zeros. Conversely, every exponential sum with at least two terms and only real zeros is, up to a nonvanishing exponential factor, the restriction of a Lee-Yang polynomial to a positive line in the torus, see \cite[Theorem~1.1]{ACV2024}. An \emph{exponential polynomial} is an entire function of the form
    \begin{equation}\label{ES}
    f(z)=\sum_{j=1}^mP_j(z)e^{w_jz},
    \end{equation}
where the \emph{multipliers} $P_j(z)\not\equiv 0$ are polynomials and the \emph{frequencies} $w_j\in\C$ are pairwise distinct. We call $f$ an \emph{exponential sum} when the multipliers are constants.
It is allowed that one of the frequencies $w_j$ vanishes. For example, the finite partial sums
	$$
	\sum_{n\leq M}\frac{1}{n^z}=\sum_{n\leq M}e^{(-\log n)z}
	$$
of the \emph{Riemann zeta-function} $\zeta(z)$ are exponential sums.

Following D'Aquino, Macintyre and Terzo~\cite{DMT}, denote by $\mathcal{E}$ the ring of exponential sums, including the zero function, under the usual addition and multiplication. Its {\it units} are the functions $ce^{wz}$ with $c\neq0$ and $w\in\C$. Every nonzero nonunit has at least two terms and hence infinitely many zeros \cite[pp.~57--58]{PT}.

A nonzero nonunit $f\in\mathcal{E}$ is called {\it reducible} if $f=gh$ for some nonunits $g,h\in\mathcal{E}$, and {\it irreducible} otherwise.

The support of $f\in\E$,
denoted by $\text{supp} (f)$, is the $\Q$-space ($=$ vector space over the field of rational numbers) generated by the
frequencies $w_1, \ldots, w_m$ of $f$. If $\dim \text{supp}(f)=1$, we say that $f$ is {\it simple}. Up to a unit, every nonunit simple exponential sum is a polynomial in $e^{wz}$ for some $w\neq0$, and thus a finite product of factors $1-\gamma e^{wz}$ with $\gamma\neq0$. Each such factor splits in $\E$ as $(1-be^{wz/2})(1+be^{wz/2})$, where $b^2=\gamma$. Hence every nonunit simple exponential sum is reducible.
Further note that if $f$ is simple, then $f^n$ is also simple for $n\in\N^+$.

By Ritt's factorization theorem \cite{Ritt}, see also \cite[Theorem~2.6]{DMT}, every nonzero $f\in\E$ can be written as
$$
 f=U(S_1S_2\cdots S_s)(I_1I_2\cdots I_i),
$$
where $U$ is a unit, $S_1,\ldots,S_s$ are nonunit simple factors with pairwise distinct one-dimensional supports, and $I_1,\ldots,I_i$ are irreducible. The factorization is unique up to order and multiplication by units.

In what follows, let us recall Shapiro's conjecture on the common zeros of two exponential sums in $\E$. According to the literature \cite{DMT,PT},
this question was posed by H.~L.~Montgomery at the 1974 \emph{J\'anos
Bolyai Society Colloquium on Number Theory}, and he attributed it to H.~S.~Shapiro, who in turn had stated it in the form of a conjecture \cite{Shapiro} in 1958:

\bigskip
\noindent
\textbf{Shapiro's conjecture.} \emph{If two exponential sums in $\E$ have infinitely many zeros in common, they are both multiples of  some third (entire transcendental) exponential sum with infinitely many zeros~in~$\E$.}

\bigskip
If one of the two exponential sums is simple, the conjecture was proved by van der Poorten and Tijdeman \cite[Section~4]{PT}. Their formulation equivalent to the Skolem--Mahler--Lech theorem allows polynomial multipliers in the other function \cite[Section~5, Proposition~1]{PT}.
In 2014 D'Aquino, Macintyre and Terzo \cite{DMT} proved Shapiro's conjecture under Schanuel's conjecture concerning the transcendence degree of complex numbers and their exponents over $\Q$. Despite the
considerable interest, Shapiro's conjecture remains unsolved in general.

Ritt's factorization reduces the case of infinitely many common zeros to a single pair of factors with infinitely many common zeros. In view of the simple case, it remains to prove that two nonassociate irreducible exponential sums have at most finitely many common zeros.
A nonzero element $f\in\mathcal{E}$ is called \emph{square-free} if there is no non-unit element $h\in\mathcal{E}$ such that $h^2 \mid f$.
This yields an equivalent statement to Shapiro's conjecture.

\bigskip
\noindent
\textbf{Equivalent statement of Shapiro's conjecture}.
 \emph{Every square-free exponential sum in $\E$ has at most finitely many multiple zeros}.
\bigskip

\begin{example}\label{Common.ex}
In \cite[Lemma~2]{OU} Olevskii and Ulanovskii show that the function
    $$
    f(z)=e^{i\pi z}-e^{-i\pi z}+\alpha e^{iz}-\alpha e^{-iz}=e^{-i\pi z}g(z),
    $$
where $g(z)=e^{2\pi iz}-1+\alpha e^{(\pi+1)iz}-\alpha e^{(\pi-1)iz}$,
has only real zeros for any real $|\alpha|\leq 1/2$. A proof that every zero of $f$ is real may be found in \cite[Example~2.7]{ACV2024}. Since $e^{-i\pi z}$ is zero free, we see $g$ has only real zeros when $\alpha\in\R$ and $|\alpha|\leq 1/2$. Differentiating gives
    $$
    g'(z)=ie^{(\pi-1)iz}\left(2\pi e^{(\pi+1)iz}+(\pi+1)\alpha e^{2iz}-(\pi-1)\alpha\right).
    $$
Suppose that $z_0\in\R$ is a zero of $g'(z)$. Then
    $$
    |g'(z_0)|\geq |2\pi e^{(\pi+1)iz_0}|-|(\pi+1)\alpha e^{2iz_0}|-|(\pi-1)\alpha|=2\pi-2\pi|\alpha|>0,
    $$
which is impossible. It is obvious that $g$ and $g'$ have no common zeros. Since $f = e^{-i\pi z}g$, it follows that $f$ and $f'$ also have no common zeros.
\end{example}

The example above provides an instance of a square-free exponential sum with only simple real zeros, consistent with the equivalent formulation of Shapiro's conjecture. This motivates us to investigate common zeros of an exponential sum with only real zeros and its derivative.
We hope to prove the following statement.

\bigskip
\emph{A square-free exponential sum in $\E$ with only real zeros has at most finitely many multiple zeros}.

\bigskip

Multiplication by a unit translates all frequencies by the same constant and preserves zero multiplicities. We therefore compare the number of terms with the dimension of the $\Q$-span of the frequency differences $w_j-w_1$. As a partial result toward this conjecture, we establish the following theorem.

 \begin{theorem}\label{one.theorem}
 Let $f\in\E$ be an exponential sum of the form \eqref{ES} with constant multipliers $P_j$, $j=1,\ldots,m$. Suppose that $f$ has only real zeros and
    $$
    m< 2\dim_{\Q}\operatorname{span}_{\Q}\{w_2-w_1,\dots,w_m-w_1\}+1.
    $$
 Then $f$ and $f'$ have at most one common zero. Moreover, if such a common zero exists, it is a zero of $f$ of multiplicity exactly two.
 \end{theorem}

The hypotheses of Theorem~\ref{one.theorem} imply that $f$ is square-free. Indeed, if $h^2\mid f$ for a nonunit $h$, then the infinitely many zeros of $h$ would all be multiple zeros of $f$. The following example shows that the strict inequality in the term count is sharp. Example~\ref{except.exa}, with four terms and difference space of dimension two, attains the bound of one common zero.

 \begin{example}
 Let $f = e^z\left(e^{2iz}+e^{-2iz}+2\right) = e^z(e^{iz}+e^{-zi})^2$. Here  $\dim_{\Q}\operatorname{span}_{\Q}\{2i,-2i\}=1$ and $m=3$, so $m = 2\dim_{\Q}\operatorname{span}_{\Q}\{2i,-2i\}+1$.
The exponential sum $f$ and its derivative $f'$ have infinitely many common zeros. In particular, $f$ is reducible and not square-free.
 \end{example}

This paper is organized as follows. In Section \ref{sec:lee-yang}, we recall the definition and
basic properties of Lee--Yang polynomials. We also discuss properties of their
multiple zeros and present several criteria to determine whether a polynomial is a Lee--Yang polynomial. In Section \ref{sec:real-zeros}, we use Lee--Yang polynomials to investigate exponential sums having only real zeros, including their zero distribution and zero multiplicities. The results in Section \ref{sec:real-zeros} serve as the main technical tool for proving our main theorem.
Finally, the proof of the main result is presented in Section \ref{sec:main-proof}.

\noindent\textbf{AI statement.} ChatGPT 6.2 Astra was used solely to check spelling and grammar. The authors reviewed all edits and take full responsibility for the content of the manuscript.

 \section{Lee-Yang Polynomials}\label{sec:lee-yang}

 Let $P$ be a polynomial in $n$ complex variables of the form
    $$
    P(z_1,\ldots,z_n)=\sum_{\alpha\in A}C_\alpha z^{\alpha}=\sum_{\alpha\in A}C_{\alpha_1\ldots\alpha_n}z_1^{\alpha_1}\cdot\ldots\cdot z_n^{\alpha_n},
    $$
 where $A\subset\Z_{\geq 0}^n$ is finite and each $\alpha\in A$ is a multi-index $(\alpha_1,\ldots,\alpha_n)$. We set $C_\beta=0$ for $\beta\notin A$.
 We call $P$ \emph{multiaffine} if $\deg_{z_j}P\leq 1$ for every $j=1,\ldots,n$.
 The set of multiaffine polynomials in $n$ variables is denoted by $\mathbb{A}_n$.

Fix a vector $\mathbf d=(d_1,\ldots,d_n)\in\Z_{\geq 0}^n$ of degree bounds satisfying $\deg_{z_j}P\leq d_j$ for each $j=1,\ldots,n$.
Writing $0\leq\alpha\leq\mathbf d$ for $0\leq\alpha_j\leq d_j$ for all $j$, we define the \emph{involution} with respect to $\mathbf d$ by
    $$
    P^{\dagger(\mathbf d)}(z_1,\ldots,z_n)=\sum_{0\leq\alpha\leq\mathbf d}\overline{C_{\mathbf d-\alpha}}\,z^\alpha=z_1^{d_1}\cdots z_n^{d_n}\overline{P(1/\overline{z}_1,\ldots,1/\overline{z}_n)}.
    $$
Keeping $\mathbf d$ fixed gives $(P^{\dagger(\mathbf d)})^{\dagger(\mathbf d)}=P$.
For a multiaffine polynomial $P$ in $k$ variables, we omit the degree vector and write $P^\dagger$ for $P^{\dagger(\mathbf 1_k)}$, where $\mathbf 1_k=(1,\ldots,1)$.
It is clear that if $|z_1|=\cdots=|z_n|=1$, then
    $$
    |P^{\dagger(\mathbf d)}(z_1,\ldots,z_n)|=|P(z_1,\ldots,z_n)|.
    $$
The inner radius $r(P)$ of a nonconstant polynomial $P(z_1,\ldots,z_n)$ is defined by
    $$
    r(P)=\sup\{r\geq 0:~P(z_1,\ldots,z_n)\neq 0\quad \text{whenever}\quad  |z_1|<r,\ldots,|z_n|<r\}.
    $$
If $P(z_1,\ldots,z_n)$ is a nonzero constant, then $r(P)=\infty$. For nonconstant $P$, the boundary argument of \cite[p.~591]{Ruelle2010} gives $z_1,\ldots,z_n$ with $P(z_1,\ldots,z_n)=0$ satisfying $|z_1|=\cdots=|z_n|=r(P)$.
A nonconstant polynomial $P(z_1,\ldots,z_n)\in\C[z_1,\ldots,z_n]$
 is a \emph{Lee-Yang polynomial} if $r(P)=r(P^{\dagger(\mathbf d)})=1$, where $d_j=\deg_{z_j}P$ for each $j$.
 The name comes from the Lee--Yang circle theorem. Borcea and Br\"{a}nd\'{e}n studied these polynomials in their work on stability \cite{BB2009,BB2009-2}.
In particular, if $P$ is a single-variable Lee--Yang polynomial, then every zero of $P$ lies on the unit circle.

 \subsection{Characterization of Lee-Yang polynomials}

Before applying \hyperref[thm:ruelle]{Ruelle's theorem} to a Lee--Yang polynomial $Q$, we omit any variables on which $Q$ does not depend. The involution on an adjoint polynomial retains all the other variables of $Q$, including those on which the adjoint does not depend.
For $P\in\mathbb{A}_n$, set
    $$
    \Psi_{P}(z_1,\ldots,z_{n+1})=z_{n+1}P^\dagger(z_1,\ldots,z_n)+P(z_1,\ldots,z_n).
    $$
 It is obvious that $\Psi_{P}^\dagger=\Psi_{P}$ and $\Psi_{P}\in\mathbb{A}_{n+1}$. The following theorem is on the characterization of Lee-Yang polynomials, see \cite{Ruelle2010}.

 \bigskip
 \noindent
 \phantomsection\label{thm:ruelle}\textbf{Ruelle's theorem}: \emph{A polynomial $Q\in\mathbb{A}_{n+1}$ of degree one in each variable is a Lee-Yang polynomial if and only if $Q=c\Psi_{P}$, where $|c|=1$ and $P\in\mathbb{A}_{n}$ satisfies $r(P)\geq 1$.}

  \bigskip

 In fact, according to the proof of \hyperref[thm:ruelle]{Ruelle's theorem}, see \cite[pp.~592-593]{Ruelle2010},
 we know that if
 $Q\in\mathbb{A}_{n+1}$ is a Lee-Yang polynomial, then for each $j=1,\ldots,n+1$, there exists
 a polynomial $P_j\in\mathbb{A}_{n}$ satisfying $r(P_j)\geq 1$ such that
    $$
    Q(z_1,\ldots,z_{n+1})=c_j\left(z_jP_j^\dagger(z_1,\ldots,z_{j-1},z_{j+1},\ldots,z_{n+1})+
    P_j(z_1,\ldots,z_{j-1},z_{j+1},\ldots,z_{n+1})\right),
    $$
 where $|c_j|=1$. We call $P_j$ an \emph{adjoint polynomial} of $Q$ associated with $z_j$. Obviously, the adjoint polynomial of $Q$ associated with each $z_j~(j=1,\ldots,n+1)$ is not unique.
 In particular, suppose that for some $s\in\N^+$ such that $1\leq s\leq n+1$, an adjoint polynomial $P_s$ of the Lee-Yang polynomial $Q$ associated with $z_s$ is itself a Lee-Yang polynomial. Let $M_s$ be the product of the variables $z_j$, $j\ne s$, on which $P_s$ does not depend, with the empty product equal to $1$. In its own variables $P_s$ is self-inversive up to a unit factor by \cite[Theorem~3]{Ruelle2010}. In the full adjoint space this gives $P_s^\dagger=\eta_s M_s P_s$ for some $|\eta_s|=1$. Thus
    $$
    Q=c_s(z_sP_s^\dagger+P_s)=c_sP_s(1+\eta_s z_s M_s).
    $$
Both factors are nonconstant. This yields the following proposition.

 \begin{proposition}
 A Lee-Yang polynomial $Q\in\mathbb{A}_{n+1}$ is reducible,
 provided that some adjoint polynomial of $Q$ is a Lee-Yang polynomial.
 \end{proposition}

Let $Q(z_1,\ldots,z_n)$ be a non-multiaffine polynomial and write $\mathbf d=(d_1,\ldots,d_n)$, where $d_j=\deg_{z_j}Q$.
Polarization replaces each $z_j$ with $d_j$ variables $z_{j,k}$, $1\leq k\leq d_j$, giving a total of $|\mathbf d|:=\sum_{j=1}^n d_j$ variables.
The polarization of $Q$ is the unique multiaffine polynomial $P\in\mathbb A_{|\mathbf d|}$ that is symmetric in each group of variables and satisfies
    $$
    \left.P\right|_{z_{j,k}=z_j}=Q(z_1,\ldots,z_n).
    $$
Thus the Lee--Yang property of $Q$ can be tested on its polarization $P$, see \cite[Section~10]{Ruelle2010}. Hence, we have the following propositions.

\begin{proposition}\label{LeeYang}
Let $Q(z_1,\ldots,z_n)$ be a nonconstant polynomial in $n$ complex variables, and let $d_j$ denote
the degree of $Q(z_1,\ldots,z_n)$ in the variable $z_j$ for each $j=1,\ldots,n$.
Then the polynomial $Q(z_1,\ldots,z_n)$ is a Lee-Yang polynomial if and only if there exist a nonzero integer vector $\mathbf t=(t_1,\dots,t_n)$ with $0\le t_j\le d_j$ for all $j$, a polynomial $G$ with $\deg_{z_j}G\le d_j-t_j$ for all $j$, and a complex constant $c$ with $|c|=1$, such that
    $$
    Q(z_1,\ldots,z_n)=c\left(z_1^{t_1}\cdots z_n^{t_n}G^{\dagger(\mathbf d-\mathbf t)}(z_1,\ldots,z_{n})+G(z_1,\ldots,z_{n})\right),
    $$
where $\mathbf d=(d_1,\ldots,d_n)$,
    $$
    G^{\dagger(\mathbf d-\mathbf t)}(z_1,\ldots,z_{n})=z_1^{d_1-t_1}\cdots z_{n}^{d_{n}-t_n}\overline{G(1/\overline{z}_1,\ldots,1/\overline{z}_{n})},
    $$
and $r(G)\geq 1$.
\end{proposition}

\begin{proposition}\label{LeeYang2}
For any Lee-Yang polynomial $Q(z_1,\ldots,z_n)$, there exists a Lee-Yang polynomial $P(z_1,\ldots,z_n)$ in $n$ complex variables satisfying $P^{\dagger(\mathbf d)}=P$ with $\mathbf d=(\deg_{z_1}Q,\ldots,\deg_{z_n}Q)$ such that $Q=cP$, where $|c|=1$.
\end{proposition}

\begin{proof}
In the representation of Proposition~\ref{LeeYang}, take $P=c^{-1}Q$. The two summands of $P$ are interchanged by the $\mathbf d$-involution, so $P^{\dagger(\mathbf d)}=P$.
\end{proof}

 There is another way to determine whether a polynomial $P(z_1,\ldots,z_n)$ is a Lee-Yang polynomial by its amoeba.
 The \emph{amoeba} $\mathcal{A}(P)$ of a polynomial $P(z_1,\ldots,z_n)\in\C[z_1,\ldots,z_n]$ is the image of the variety of $P(z_1,\ldots,z_n)$ under the map $(\C\setminus\{0\})^n\to\R^n$ taking $(z_1,\ldots,z_n)$ to
$(\log|z_1|,\ldots,\log|z_n|)$. Equivalently,
    $$
    \mathcal{A}(P)=\{x\in\R^n: \exists~\theta\in(\R/ 2\pi\Z)^n\quad s.t. \quad P(e^{x+i\theta})=0\}.
    $$
We denote the complement of $\mathcal{A}(P)$ by $\mathcal{A}(P)^c:=\R^n\setminus\mathcal{A}(P)$, which consists of finitely many connected components. A result given by Gelfand, Kapranov, and Zelevinsky states that every connected component of the complement of $\mathcal{A}(P)$ is open and convex, see \cite[Chapter 6]{GKZ1994}. A nonconstant polynomial $P(z_1,\ldots,z_n)\in\C[z_1,\ldots,z_n]$ with $P(0)\neq 0$ is a Lee-Yang polynomial if and only if $\R^n_{>0}\cup\R^n_{<0}\subset\mathcal{A}(P)^c$, see \cite[Lemma~2.4]{ACV2024}.

The amoeba of a polynomial $P=\sum_{\alpha\in A}C_\alpha z^{\alpha}$ is closely related to its Newton polytope.
The \emph{Newton polytope} of the polynomial $P$ is the convex hull in $\R^n$ of the set
    $$
    \text{supp}(P):=\{\alpha\in\Z^n: C_\alpha\neq 0\},
    $$
which is denoted by $\mathcal{N}_P$.
By \cite[Theorem~2.8]{FPT-2000}, we know the number of connected components of the amoeba complement $\mathcal{A}(P)^c$ is at least the number of vertices of the Newton polytope $\mathcal{N}_P$
and at most equal to the total number of lattice points in $\mathcal{N}_P\cap \Z^n$.
For any lattice point $\nu\in\mathcal{N}_P$, the dual cone $C_\nu$ of $\mathcal{N}_P$ at $\nu$ is defined by
    $$
    C_\nu:=\{s\in\R^n:~\langle s,\nu\rangle=\max_{\alpha\in\mathcal{N}_P}\langle s,\alpha\rangle\}.
    $$
Let \(F\) be the smallest face of \(\mathcal N_P\) containing \(\nu\). Then \(\dim C_\nu=n-\dim F\). In particular, \(C_\nu\) has nonempty interior in \(\mathbb R^n\) if and only if \(\nu\) is a vertex of \(\mathcal N_P\). If \(\nu\) is an interior point of \(\mathcal N_P\) in \(\mathbb R^n\), then \(C_\nu=\{0\}\).

\subsection{Multiplicity of zeros of Lee--Yang polynomials}
Let $Q(z_1,\ldots,z_n)\in\C[z_1,\ldots,z_n]$. Denote the gradient of $Q$ by
    $$
    \nabla Q=\left(\frac{\partial Q}{\partial z_1},\cdots,\frac{\partial Q}{\partial z_n}\right).
    $$
For a multi-index $\mathbf{t}=(t_1,\ldots,t_n)$ with non-negative integer entries, we define the mixed partial derivative operator as
    $$
    \partial^{\mathbf{t}}:=\frac{\partial^{|\mathbf{t}|}}{\partial z_1^{t_1}\cdots\partial z_n^{t_n}},
    $$
where $|\mathbf{t}|=t_1+\cdots+t_n$ is the total order.
A point $\mathbf{z}^{0}=(z_1^{0},\ldots,z_n^{0})$ is a zero of $Q$ with multiplicity $m$,
provided that
    \begin{itemize}
    \item
    $\partial^{\mathbf{t}}Q(\mathbf{z}^{0})=0$ for all multi-indices $\mathbf{t}$ with $|\mathbf{t}|<m$,
    \item
    there exists at least one multi-index $\mathbf{t}$ with $|\mathbf{t}|=m$
such that $\partial^{\mathbf{t}}Q(\mathbf{z}^{0})\neq 0$.
    \end{itemize}
In particular, if $Q(\mathbf{z}^{0})=0$, then a point $\mathbf{z}^{0}=(z_1^{0},\ldots,z_n^{0})$ is a multiple zero of $Q$ if and only if $\nabla Q(\mathbf{z}^{0})=0$.

For a Lee-Yang polynomial $Q(z_1,\ldots,z_n)$, its multiple
zeros on the unit torus $\mathbb{T}^n$ can be characterized in several equivalent ways. The following lemma formalizes these characterizations in terms of zero multiplicities, see \cite[Lemma~3.6]{AV2024}.

\begin{lemma}\label{AV.lemma}
Let $Q(z_1,\ldots,z_n)$ be a Lee--Yang polynomial,
and let $\ell\in\R^n_{> 0}$ be a fixed non-zero vector.
For $t_0\in\R$, the following statements are equivalent.
\begin{itemize}
\item
The function $f(t)=Q(\exp(it\ell))$ has a zero at $t=t_0$ of multiplicity $m$.
\item
The function $F\left(\mathbf{x}\right)=Q\left(\exp(i\mathbf{x})\right)$ has a zero at $\mathbf{x}_0=t_0\ell$ of multiplicity $m$.
\item
The function $Q(\mathbf{z})$ has a zero at $\mathbf{z}_0=\exp(it_0\ell)$ of multiplicity $m$.
\item
The function $q(s)=Q(s\exp(it_0\ell))$ has a zero at $s=1$ of multiplicity $m$.

\end{itemize}
\end{lemma}

The following results reveal the relation between the inner radius of the adjoint
polynomials of a Lee--Yang polynomial and its multiple zeros.

\begin{theorem}\label{2.4.theorem}
 Suppose that $Q\in\mathbb{A}_n$ is a Lee-Yang polynomial, and $\mathbf{z}^{0}=(z_1^{0},\ldots,z_n^{0}) \in\mathbb{T}^n$.
 If $\mathbf{z}^{0}$ is a  multiple zero of $Q$, then
 each adjoint polynomial $P_j$ of $Q$ associated with $z_j$ satisfies $r(P_j)=1$.
\end{theorem}

\begin{proof}
Since $Q(z_1,\ldots,z_n)$ is a multiaffine Lee--Yang polynomial, \hyperref[thm:ruelle]{Ruelle's theorem} gives the decomposition
    \begin{equation}\label{Q.eq}
    Q(z_1,\ldots,z_n)=c_j\left(z_jP_j^\dagger(z_1,\ldots,z_{j-1},z_{j+1},\ldots,z_n)+
    P_j(z_1,\ldots,z_{j-1},z_{j+1},\ldots,z_n)\right),
    \end{equation}
where $|c_j|=1$ for $j=1,\ldots,n$. Suppose that $\mathbf{z}^{0}$ is a zero of $Q(z_1,\ldots,z_n)$ of multiplicity $m\geq 2$. It implies that $Q(\mathbf{z}^{0})=0$, and
    $$
    \nabla Q(\mathbf{z}^{0})=\left(\frac{\partial Q}{\partial z_1},\cdots,\frac{\partial Q}{\partial z_n}\right)(\mathbf{z}^{0})=0.
    $$
Therefore, it yields that for each $j=1,\ldots,n$,
    $$
    P_j^\dagger(z_1^{0},\ldots,z_{j-1}^0,z_{j+1}^0,\ldots,z_n^{0})=0.
    $$
Combined with the identity \eqref{Q.eq} and the condition \(Q(\mathbf z^0)=0\), we further obtain
that
    $$
    P_j(z_1^{0},\ldots,z_{j-1}^0,z_{j+1}^0,\ldots,z_n^{0})=0
    $$
for each $j=1,\ldots,n$.
In addition, since $r(P_j)\geq 1$ and $\mathbf{z}^{0}=(z_1^{0},\ldots,z_n^{0}) \in\mathbb{T}^n$, we therefore conclude that $r(P_j)=1$ for $j=1,\ldots,n$.
\end{proof}

\begin{theorem}\label{2.5.theorem}
 Suppose that $Q\in\mathbb{A}_n$ is a Lee--Yang polynomial, and
 $P_s$ is the adjoint polynomial of $Q$ with respect to $z_s$ for some $s=1,\ldots,n$.
If $r(P_s)=1$, $Q$ has a multiple zero on $\mathbb{T}^n$.
\end{theorem}

\begin{proof}
Without loss of generality, we assume that $s=1$. For simplicity, we write $P_s$ as $P$ in the following proof. Since $r(P)=1$, the discussion in \cite[Page~591]{Ruelle2010} guarantees that there exist $t\in\R_{> 0}$ and $\ell'=(l'_2,\ldots,l'_n)\in\R^{n-1}$ such that
    $$
    P(e^{il'_2t},\ldots,e^{il'_nt})=0.
    $$
Let $l_j=l'_j+2k\pi/t$, where $k\in\N$ is large enough that $\ell=(l_2,\ldots,l_n)\in\R^{n-1}_{> 0}$. Obviously,
    $$
    P(e^{il_2t},\ldots,e^{il_nt})=0.
    $$
In addition, since $e^{i\ell t}\in\mathbb{T}^{n-1}$, we have
    $$
    \left|P^\dagger(e^{il_2t},\ldots,e^{il_nt})\right|
    =\left|P(e^{il_2t},\ldots,e^{il_nt})\right|
    =0.
    $$
It follows by \hyperref[thm:ruelle]{Ruelle's theorem} \cite{Ruelle2010} that
    $$
    Q(z_1,e^{il_2t},\ldots,e^{il_nt})=c\bigl(z_1P^\dagger(e^{il_2t},\ldots,e^{il_nt})
    +P(e^{il_2t},\ldots,e^{il_nt})\bigr)=0,
    $$
where $z_1\in\C$ and $|c|=1$. Let $A$ be the support of $P$. Since $P$ is multiaffine, every $\alpha=(\alpha_2,\ldots,\alpha_n)\in A$ satisfies $\alpha_j\in\{0,1\}$ for all $j=2,\ldots,n$. Define
    $$
    f(x)=P(e^{il_2x},\ldots,e^{il_nx})=
    \sum_{\alpha\in A}C_{\alpha_2\ldots\alpha_n}e^{i(\alpha_2l_2+\cdots+\alpha_nl_n)x}.
    $$
The function $f(x)$ is entire, in particular, analytic on $\R$. Set $L=l_2+\cdots+l_n$. For real $x$ we have
   $$
    P^\dagger(e^{il_2x},\ldots,e^{il_nx})=e^{iLx}\overline{P(e^{il_2x},\ldots,e^{il_nx})}
    =e^{iLx}\sum_{\alpha\in A}\overline{C_{\alpha_2\ldots\alpha_n}}e^{-i(\alpha_2l_2+\cdots+\alpha_nl_n)x}
    =e^{iLx}\overline{f(x)}.
   $$
For each $l_1>0$, define the entire function
    $$
    F(x):=c^{-1}Q(e^{il_1x},e^{il_2x},\ldots,e^{il_nx}).
    $$
Then $F(t)=0$, and $F(x)=e^{i(L+l_1)x}\overline{f(x)}+f(x)$ for real $x$.
In addition, when $x\in\R$ we have
    $$
    f'(x)=i\sum_{\alpha\in A}(\alpha_2l_2+\cdots+\alpha_nl_n)C_{\alpha_2\ldots\alpha_n}e^{i(\alpha_2l_2+\cdots+\alpha_nl_n)x}
    ,
    $$
and
    $$
    \left(\overline{f(x)}\right)'=-i\sum_{\alpha\in A}(\alpha_2l_2+\cdots+\alpha_nl_n)\overline{C_{\alpha_2\ldots\alpha_n}}e^{-i(\alpha_2l_2+\cdots+\alpha_nl_n)x}
    =\overline{f'(x)}.
    $$
Since $f(t)=0$, differentiation along the real axis gives
    $$
    F'(t)=e^{i(L+l_1)t}\overline{f'(t)}+f'(t).
    $$
If $f'(t)=0$, then $F'(t)=0$ for every $l_1>0$. Otherwise $-f'(t)/\overline{f'(t)}$ has modulus one. Since $t>0$, choose $l_1>0$ with $e^{i(L+l_1)t}=-f'(t)/\overline{f'(t)}$. In either case,
    $$
    e^{i(L+l_1)t}\overline{f'(t)}+f'(t)=0.
    $$
Since every $l_j>0$ and $Q$ has no zero in $\D^n$, we have $F(x)\ne0$ whenever $\operatorname{Im}x>0$. Thus $F$ is not identically zero and $x=t$ is a multiple zero of $F(x)$. Using Lemma \ref{AV.lemma}, we derive that
$Q(\mathbf{z})$ has a multiple zero at $\mathbf{z}=\exp(it\widetilde{\ell})\in\mathbb{T}^n$, where
$\widetilde{\ell}=(l_1,\ldots,l_n)\in\R^n_{> 0}$.
\end{proof}

As an immediate
consequence of Theorems \ref{2.4.theorem} and \ref{2.5.theorem}, we obtain the following corollary.

\begin{corollary}
 Suppose that $Q\in\mathbb{A}_n$ is a Lee--Yang polynomial.
 For each $j=1,\ldots,n$, let $P_j$ be the adjoint polynomial of $Q$ with respect to $z_j$.
 If there exists $s\in\{1,\ldots,n\}$ such that $r(P_s)=1$, then
 $r(P_j)=1$ for all $j=1,\ldots,n$.
\end{corollary}

\begin{proof}
Theorem~\ref{2.5.theorem} gives a multiple zero on $\mathbb T^n$ from $r(P_s)=1$. At that zero, Theorem~\ref{2.4.theorem} gives $r(P_j)=1$ for every $j$.
\end{proof}

\section{Exponential sums with only real zeros}\label{sec:real-zeros}

In order to prove our main theorems,
we establish foundational results regarding the zero distribution of exponential sums with only real zeros. In this section, our goal is to focus on the following problems, which are main tools to prove Theorem~\ref{one.theorem}. The approach to problems presented below is based on the properties of Lee--Yang polynomials.

\bigskip
\noindent
\refstepcounter{problem}\textbf{Problem \theproblem.} Given an exponential sum $f\in\E$, characterize those $f$ for which all zeros are real.

\bigskip
\noindent
\refstepcounter{problem}\label{prob:simple-real-zeros}\textbf{Problem \theproblem.} Given an exponential sum $f\in\E$, characterize those $f$ for which all zeros are simple and real.

\subsection{Criteria for exponential sums with only real zeros}

If $f\in\E$ has only real zeros, it follows by P\'{o}lya's theorem \cite[Theorem 2.5]{HITW} or \cite[Lemma~2.1]{ACV2024} that, after combining equal frequencies and omitting zero coefficients, we may write
    \begin{equation}\label{Realzero.eq}
    f(z)=e^{az}\left(c_0+\sum_{j=1}^m c_j e^{iw_jz}\right),
    \end{equation}
where $a\in\C$, $w_0=0<w_1<\cdots<w_m$, and $c_0,\ldots,c_m$ are nonzero. The case $m=0$ gives a unit.
Combining Proposition~\ref{LeeYang2} and \cite[Theorem~1.1]{ACV2024}, we have
the following lemma.

\begin{lemma}\label{ER.lemma}
Suppose that an exponential sum $f\in \E$ has only real zeros. Then $f$ is of the form
    \begin{equation}\label{Sin.eq}
f(z)=e^{\alpha z+\beta}\left(b_0+\sum_{j=1}^s\left(a_j\cos(\gamma_jz)+b_j\sin(\gamma_jz)\right)\right),
    \end{equation}
where $b_0,a_j,b_j\in\R$, $0<\gamma_1<\cdots<\gamma_s$, and $\alpha,\beta\in\C$. The sum is empty if $s=0$.
\end{lemma}

\begin{proof}
For a unit the assertion follows with $s=0$. Otherwise write $f$ as in \eqref{Realzero.eq} and let
    $$
    n=\dim_{\mathbb Q}\operatorname{span}_{\mathbb{Q}}\{w_1,\dots,w_m\}.
    $$
Hence, by \cite[Theorem~1.1]{ACV2024} there exists a Lee-Yang polynomial $P\in\C[z_1,\ldots,z_n]$ and $\mathbf{L}=(l_1,\ldots,l_n)\in\R^n_+$ such that
    $$
    f(z)=e^{az}P(e^{il_1z},\ldots,e^{il_nz}),
    $$
where $l_1,\ldots,l_n$ are linearly independent over $\Q$.
Set $\mathbf{d}=(d_1,\ldots,d_n)$, where $d_1,\ldots,d_n$ are degrees of the polynomial $P$ in each variable $z_1,\ldots,z_n$, and
    $$
    P(z_1,\ldots,z_n)=\sum_{k_1=0}^{d_1}\cdots\sum_{k_n=0}^{d_n}C_{k_1\cdots k_n}z^{k_1}_1\cdots z_n^{k_n}.
    $$
The involution with respect to $\mathbf d$ gives
    $$
    P^{\dagger(\mathbf d)}(z_1,\ldots,z_n)=\sum_{k_1=0}^{d_1}\cdots\sum_{k_n=0}^{d_n}\overline{C_{k_1\cdots k_n}}z^{d_1-k_1}_1\cdots z_n^{d_n-k_n}.
    $$
By Proposition~\ref{LeeYang2}, we may choose $|c|=1$ so that $cP$ is self-reciprocal with respect to $\mathbf d$. Thus $cC_k=\overline{cC_{\mathbf d-k}}$ for each multi-index $0\leq k\leq\mathbf d$.
Put $D=\langle\mathbf d,\mathbf L\rangle$. Since the $l_j$ are linearly independent over $\Q$, distinct indices give distinct frequencies. On the full support $\{w_0,\ldots,w_m\}$ the reflection pairs $\langle k,\mathbf L\rangle$ with $D-\langle k,\mathbf L\rangle$. A frequency $D/2$, if present, pairs with itself and its coefficient in $cP$ is real.
Centering at $D/2$ gives
    \begin{equation}\label{H.eq}
    f(z)=e^{\alpha z+\beta}\left(b_0+\sum_{j=1}^s\left(H_je^{i\gamma_jz}+\overline{H_j}e^{-i\gamma_jz}\right)\right),
    \end{equation}
where $\alpha=a+iD/2$, $e^\beta=c^{-1}$, $b_0\in\R$, and $0<\gamma_1<\cdots<\gamma_s$ list the positive centered frequencies with $H_j\ne0$. We take $b_0=0$ when the center is absent. Expanding each conjugate pair gives \eqref{Sin.eq}.
\end{proof}

A \emph{real entire function} is an entire function that assumes only real values on the real axis. If a real exponential sum $f\in\E$ has only real zeros, then $\alpha,\beta$ can be chosen real in \eqref{Sin.eq} and \eqref{H.eq}. Indeed, the factor in parentheses is real on $\R$, so the exponential factor is real there; its constant sign can be absorbed into the coefficients. From Lemma \ref{ER.lemma}, we have the following corollary.

\begin{corollary}\label{cos.corollary}
Suppose that an exponential sum $f\in \E$ has only real zeros. Then $f$ is of the form
    $$
    f(z)=e^{\alpha z+\beta}\sum_{j=0}^n A_j\sin(\gamma_jz+\theta_j),
    $$
where $A_j\in\R_+$, $\theta_j\in\R$ and $\gamma_j\in\R$ for $j=0,1,\ldots,n$ such that $0\leq\gamma_0<\gamma_1<\cdots<\gamma_n$, and $\alpha,\beta\in\C$.
In particular, if $f$ is a real entire function, then $\alpha,\beta$ can be chosen real.
\end{corollary}

\begin{remark}
Lemma \ref{ER.lemma} shows that any exponential sum $f\in\E$ with only real zeros has the representation \eqref{H.eq} or \eqref{Sin.eq}. We emphasize that it is not necessary all zeros of $f$ are real even if $f\in\E$ of the form \eqref{Sin.eq}. For instance, the exponential sum $f=\sin z+2$ has no real zeros.
\end{remark}

It is known that if a polynomial $P(z)$ has only real zeros, then all zeros of $P'(z)$ are real by Rolle's mean value theorem.
It is not true for exponential sums, see Example~\ref{Common.ex}.
Corollary \ref{cos.corollary} states that if $f\in\E$ has only real zeros, then there exists a unit $a\in\E$ such that $g:=af$ is a real entire function.
For a nonunit $f$, the real entire factor $g$ in \eqref{H.eq} is nonconstant and has order at most one. Laguerre's theorem \cite[Page~23]{Boas} therefore gives the following interlacing property. For a unit $f$ we may choose $g(z)=e^z$.

\begin{proposition}
Suppose that $f\in\E$ has only real zeros. Then there exists a unit $a\in\E$ such that $g:=af$ is real entire and all zeros of $g$ and $g'$ are real. At a zero of $g$ of multiplicity $m$, $g'$ has multiplicity $m-1$, and between consecutive distinct zeros of $g$ there is exactly one zero of $g'$.
\end{proposition}

In the following, let us focus on coefficient conditions guaranteeing that $f\in\E$ has only real zeros. For simplicity, we denote
$f\in\E_H$, if $f$ is of the form
    $$
    f(z)=\sum_{j=1}^n\left(H_je^{i\gamma_jz}+\overline{H_j}e^{-i\gamma_jz}\right),
    $$
where $H_j\in\C\setminus\{0\}$ and $\gamma_j\in\R$ for $j=1,\ldots,n$ such that $0\leq\gamma_1<\cdots<\gamma_n$. We state several results on properties of frequencies of $f\in\E_H$ with only real zeros as follows.

\begin{theorem}\label{RealZero.theorem}
Let $n\geq 2$ be a positive integer, and let $f\in\E_H$.
If
    \begin{equation}\label{ineq.eq}
    |H_n|\geq \sum_{j=1}^{n-1}|H_j|,
    \end{equation}
then every zero of $f$ is real.
\end{theorem}

\begin{proof}
Let $\Phi(z_1,\ldots,z_n)$ be a polynomial in $n$ complex variables with degree 2 in each variable $z_1,\ldots,z_n$ such that
    \begin{equation}\label{phi.eq}
    \Phi(z_1,\ldots,z_n)=\sum_{j=1}^{n-1} H_j\left(\prod_{k=j+1}^n z_k\right)\left(\prod_{k=1}^j z_k\right)^2
    +H_n\left(\prod_{k=1}^n z_k\right)^2+
    \sum_{j=1}^{n-1}\overline{H}_j\prod_{k=j+1}^n z_k+\overline{H}_n.
    \end{equation}
Let $Q_1(z_2,\ldots,z_n)$ and $Q_2(z_2,\ldots,z_n)$ have degrees $2$ and $1$, respectively, in each of the variables $z_2,\ldots,z_n$ and be given by
    $$
    Q_1(z_2,\ldots,z_n)=H_1\prod_{k=2}^n z_k+\sum_{j=2}^{n-1} H_j\left(\prod_{k=j+1}^n z_k\right)\left(\prod_{k=2}^j z_k\right)^2
    +H_n\left(\prod_{k=2}^n z_k\right)^2,
    $$
and
    $$
    Q_2(z_2,\ldots,z_n)=\sum_{j=1}^{n-1}\overline{H}_j\prod_{k=j+1}^n z_k+\overline{H}_n.
    $$
It is obvious that $Q_1(z_2,\ldots,z_n)=(z_2\cdots z_n)Q_2^\dagger(z_2,\ldots,z_n)$. Moreover, it yields that
    $$
    \Phi(z_1,\ldots,z_n)=z^2_1Q_1(z_2,\ldots,z_n)+Q_2(z_2,\ldots,z_n).
    $$
For every $(z_2,\ldots,z_n)$ with $|z_k|<1$ for $k=2,\ldots,n$, condition \eqref{ineq.eq} gives
    $$
    |Q_2(z_2,\ldots,z_n)|\geq |\overline{H}_n|-\left(\sum_{j=1}^{n-1}|\overline{H}_j|\prod_{k=j+1}^{n} |z_k|\right)
    >|H_n|-\left( \sum_{j=1}^{n-1}|H_j|\right)\geq 0.
    $$
Each product in the sum contains at least one factor, so the strict inequality holds even in the equality case of \eqref{ineq.eq}. Thus $r(Q_2)\geq 1$.

Suppose first that $\gamma_1>0$. Apply Proposition~\ref{LeeYang} with $c=1$, $\mathbf d=(2,\ldots,2)$, $\mathbf t=(2,1,\ldots,1)$, and $G(z_1,\ldots,z_n)=Q_2(z_2,\ldots,z_n)$. Since $\mathbf d-\mathbf t=(0,1,\ldots,1)$, the reflected polynomial $G^{\dagger(\mathbf d-\mathbf t)}$ equals $Q_2^\dagger$ in the last $n-1$ variables. Hence $\Phi=z_1^2(z_2\cdots z_n)Q_2^\dagger+Q_2$ has the required form and is Lee--Yang.
Choose $z_1=e^{i\gamma_1z}$ and $z_j=e^{i(\gamma_{j}-\gamma_{j-1})z}$ for $2\leq j\leq n$. Then we derive that
    $$
    e^{i(\gamma_n-\gamma_j)z}=\prod_{k=j+1}^n z_k\quad\text{and}\quad
    e^{i(\gamma_n+\gamma_j)z}=\left(\prod_{k=j+1}^n z_k\right)\left(\prod_{k=1}^j z_k\right)^2
    $$
for $j=1,2,\ldots,n-1$. Therefore, we have
    \begin{equation*}
    \begin{split}
    f(z)&=e^{-i\gamma_nz}\left(\sum_{j=1}^n H_je^{i(\gamma_n+\gamma_j)z}+\sum_{j=1}^{n}\overline{H}_je^{i(\gamma_n-\gamma_j)z}\right)\\
    &=e^{-i\gamma_nz}\left(\sum_{j=1}^{n-1} H_j\left(\prod_{k=j+1}^n z_k\right)\left(\prod_{k=1}^j z_k\right)^2
    +H_n\left(\prod_{k=1}^n z_k\right)^2+
    \sum_{j=1}^{n-1}\overline{H}_j\prod_{k=j+1}^n z_k+\overline{H}_n\right).
    \end{split}
    \end{equation*}
 It gives us that
    $$
    f(z)=e^{-i\gamma_nz}\Phi\left(e^{i\gamma_1z},e^{i(\gamma_2-\gamma_1)z},\ldots,e^{i(\gamma_n-\gamma_{n-1})z}\right)
    $$
has only real zeros. Indeed, for $\lambda>0$ we have $|e^{i\lambda z}|=e^{-\lambda\operatorname{Im}z}$. Thus all arguments of $\Phi$ lie in the open unit disk when $\operatorname{Im}z>0$, and all lie outside the closed unit disk when $\operatorname{Im}z<0$. In either case $\Phi$ is nonzero.

Assume that $\gamma_1 = 0$. Let $\widetilde{\Phi}(z_2,\ldots,z_n)$ be a polynomial in $n-1$ complex variables with degree 2 in each variable $z_2,\ldots,z_n$ such that
    \begin{equation}
    \widetilde{\Phi}(z_2,\ldots,z_n)=\Phi(1,z_2,\ldots,z_n).
    \end{equation}
Thus, we have
    $$
    \widetilde{\Phi}(z_2,\ldots,z_n)=z_2\ldots z_n Q_2^\dagger(z_2,\ldots,z_n)+
    Q_2(z_2,\ldots,z_n).
    $$
In these $n-1$ variables take $\mathbf d=(2,\ldots,2)$, $\mathbf t=(1,\ldots,1)$, $G=Q_2$, and $c=1$. Then $\mathbf d-\mathbf t=(1,\ldots,1)$, and the displayed identity and $r(Q_2)\geq 1$ give the Lee--Yang property of $\widetilde{\Phi}$ by Proposition~\ref{LeeYang}. Since $\gamma_j-\gamma_{j-1}>0$ for $2\leq j\leq n$, the same modulus argument shows that
    $$
    f(z)=e^{-i\gamma_nz}\widetilde{\Phi}\left(e^{i(\gamma_2-\gamma_1)z},\ldots,e^{i(\gamma_n-\gamma_{n-1})z}\right)
    $$
has only real zeros.
\end{proof}

\begin{theorem}\label{independ.theorem}
Suppose that $n\geq 2$ and $f$ is of the form
    $$
    f(z)=\sum_{j=1}^n\left(H_je^{i\gamma_jz}+\overline{H_j}e^{-i\gamma_jz}\right),
    $$
where $H_j\in\C\setminus\{0\}$ for $j=1,\ldots,n$ and $0<\gamma_1<\cdots<\gamma_n$ are linearly independent over the rational field.
If $f$ has only real zeros, then
    \begin{equation}\label{ineq2.eq}
     |H_n|\geq \sum_{j=1}^{n-1}|H_j|.
    \end{equation}
\end{theorem}

\begin{proof}
Let $\Phi(z_1,\ldots,z_n)$ be a polynomial in $n$ complex variables with degree $2$ in each variable $z_1,\ldots,z_n$ such that
    \begin{equation*}
    \Phi(z_1,\ldots,z_n)=\sum_{j=1}^{n-1} H_j\left(\prod_{k=j+1}^n z_k\right)\left(\prod_{k=1}^j z_k\right)^2
    +H_n\left(\prod_{k=1}^n z_k\right)^2+
    \sum_{j=1}^{n-1}\overline{H}_j\prod_{k=j+1}^n z_k+\overline{H}_n.
    \end{equation*}
Let $Q_1$ have degree at most $2$ in each of $z_2,\ldots,z_n$, and let $Q_2$ be multiaffine in these variables. They are given by
    $$
    Q_1(z_2,\ldots,z_n)=H_1\prod_{k=2}^n z_k+\sum_{j=2}^{n-1} H_j\left(\prod_{k=j+1}^n z_k\right)\left(\prod_{k=2}^j z_k\right)^2
    +H_n\left(\prod_{k=2}^n z_k\right)^2,
    $$
and
    $$
    Q_2(z_2,\ldots,z_n)=\sum_{j=1}^{n-1}\overline{H}_j\prod_{k=j+1}^n z_k+\overline{H}_n.
    $$
It is obvious that $Q_1(z_2,\ldots,z_n)=(z_2\cdots z_n)Q_2^\dagger(z_2,\ldots,z_n)$. Moreover, it yields that
    $$
    \Phi(z_1,\ldots,z_n)=z^2_1Q_1(z_2,\ldots,z_n)+Q_2(z_2,\ldots,z_n).
    $$
Since $\gamma_1,\ldots,\gamma_n$ are linearly independent over the rational field, we conclude that $\gamma_1,\gamma_2-\gamma_1,\ldots,\gamma_n-\gamma_{n-1}$ are also linearly independent over the rational field. Choose $z_1=e^{i\gamma_1z}$ and $z_j=e^{i(\gamma_{j}-\gamma_{j-1})z}$ for $2\leq j\leq n$. Then
    $$
    e^{i(\gamma_n-\gamma_j)z}=\prod_{k=j+1}^n z_k\quad\text{and}\quad
    e^{i(\gamma_n+\gamma_j)z}=\left(\prod_{k=j+1}^n z_k\right)\left(\prod_{k=1}^j z_k\right)^2
    $$
for $j=1,2,\ldots,n-1$. Therefore, we have
    \begin{equation*}
    \begin{split}
    f(z)&=e^{-i\gamma_nz}\left(\sum_{j=1}^n H_je^{i(\gamma_n+\gamma_j)z}+\sum_{j=1}^{n}\overline{H}_je^{i(\gamma_n-\gamma_j)z}\right)\\
    &=e^{-i\gamma_nz}\left(\sum_{j=1}^{n-1} H_j\left(\prod_{k=j+1}^n z_k\right)\left(\prod_{k=1}^j z_k\right)^2
    +H_n\left(\prod_{k=1}^n z_k\right)^2+
    \sum_{j=1}^{n-1}\overline{H}_j\prod_{k=j+1}^n z_k+\overline{H}_n\right).
    \end{split}
    \end{equation*}

Let $\ell=(\gamma_1,\gamma_2-\gamma_1,\ldots,\gamma_n-\gamma_{n-1})$. Its entries are positive and linearly independent over $\Q$. Since $\Phi(e^{i\ell z})=e^{i\gamma_nz}f(z)$ has only real zeros, both rays $\{t\ell:t>0\}$ and $\{-t\ell:t>0\}$ avoid $\mathcal A(\Phi)$ by \cite[Corollary~3.3]{ACV2024}.
The support of $\Phi$ lies in $[0,2]^n$ and contains both $\mathbf 0$ and $\mathbf d=(2,\ldots,2)$. For each $s\in\R^n_{>0}$, the functional $\langle s,\cdot\rangle$ has $\mathbf d$ as its unique maximizer on the support. For $s\in\R^n_{<0}$ the unique maximizer is $\mathbf 0$. Thus
    $$
    \R^n_{>0}\subseteq\operatorname{int}C_{\mathbf d},
    \qquad \R^n_{<0}\subseteq\operatorname{int}C_{\mathbf 0}.
    $$
By \cite[Proposition~2.5(2)]{ACV2024}, the components of $\mathcal A(\Phi)^c$ containing the positive and negative rays in direction $\ell$ contain $\operatorname{int}C_{\mathbf d}$ and $\operatorname{int}C_{\mathbf 0}$, respectively. Both open orthants therefore avoid $\mathcal A(\Phi)$. As $\Phi(\mathbf 0)=\overline{H_n}\ne0$, \cite[Lemma~2.4]{ACV2024} shows that $\Phi$ is Lee--Yang.

For $|z_2|,\ldots,|z_n|<1$, we have $Q_2(z_2,\ldots,z_n)=\Phi(0,z_2,\ldots,z_n)\ne0$, so $r(Q_2)\geq 1$. Applied to this multiaffine $Q_2$, \cite[Proposition~2(e)]{Ruelle2010} bounds the modulus of each coefficient by that of its constant term. Thus
    \begin{equation}\label{Hmax.eq}
    |H_n|=\max_{1\leq j\leq n} |H_j|.
    \end{equation}
Suppose that \eqref{ineq2.eq} does not hold when $f$ has only real zeros. Assume that
    \begin{equation}\label{Hn.eq}
    |H_n|< \sum_{j=1}^{n-1}|H_j|.
    \end{equation}
Equations \eqref{Hmax.eq} and \eqref{Hn.eq} imply $n\geq 3$. Set
    $$
    v=\frac{|H_n|}{\sum\limits_{k=1}^{n-1}|H_k|}<1
    $$
and $w=\ln v/(\gamma_n-\gamma_1)<0$. Hence, it gives that
\begin{equation}\label{large.eq}
\sum\limits_{k=1}^{n-1}|H_k|e^{(\gamma_n-\gamma_k)w}
=\sum\limits_{k=1}^{n-1}|H_k|e^{\frac{\gamma_n-\gamma_k}{\gamma_{n}-\gamma_{1}}\ln v}\geq
\sum_{k=1}^{n-1}|H_k|e^{\ln v}
=v\sum\limits_{k=1}^{n-1}|H_k|
=|H_n|.
\end{equation}
For $j<n$, the quantity $|H_j|e^{(\gamma_n-\gamma_j)w}$ is at most $|H_n|$ by \eqref{Hmax.eq} and $w<0$. For $j=n$, \eqref{large.eq} bounds $|H_n|$ by the sum of the other lengths. Hence for every $j=1,\ldots,n$,
    $$
    |H_j|e^{(\gamma_n-\gamma_j)w}\leq \sum_{\substack{k=1\\k\neq j}}^n|H_k|e^{(\gamma_n-\gamma_k)w}.
    $$
By Geometric Principle, see e.g.,\cite[Pages~3-4]{Moreno}, there exist $\phi_1,\ldots,\phi_{n-1}\in[0,2\pi)$ such that
    $$
    \overline{H_n}+\sum_{k=1}^{n-1}\overline{H_k}e^{(\gamma_n-\gamma_k)w+i\phi_{n-k}}=0.
    $$
Let us set $\theta_j=\phi_{n-j+1}-\phi_{n-j}$ for $j=2,\ldots,n$, where $\phi_0=0$, and $z_j^{(1)}=e^{(\gamma_{j}-\gamma_{j-1})w+i\theta_j}$. Therefore, we see that
    $$
    \overline{H_n}+\sum\limits_{k=1}^{n-1}\overline{H_k}\prod_{j=k+1}^{n}z_j^{(1)}=0.
    $$
It yields that $Q_2(z^{(1)}_2,\ldots,z^{(1)}_n)=0$. Since $|z_j^{(1)}|<1$ for $j=2,\ldots,n$, it is a contradiction with $r(Q_2)\geq 1$. Therefore, \eqref{Hn.eq} does not hold. This completes the proof.
\end{proof}

Combining theorems \ref{RealZero.theorem} and \ref{independ.theorem}, we have the following corollary. It provides a necessary and sufficient condition for an exponential sum with only real zeros.

\begin{corollary}
Suppose that $n\geq 2$ and $f$ is of the form
    $$
    f(z)=\sum_{j=1}^nr_j\cos(\gamma_jz+\varphi_j),
    $$
where $r_j\in\R\setminus\{0\}$ and $\varphi_j\in\R$ for $j=1,\ldots,n$, and $0<\gamma_1<\cdots<\gamma_n$ are linearly independent over the rational field. Every zero of $f$ is real if and only if coefficients satisfy
    \begin{equation}\label{r.eq}
    \sum_{j=1}^{n-1}|r_j|\leq |r_n|.
    \end{equation}
\end{corollary}

Rational independence is needed for the necessity of \eqref{r.eq} in this class.

\begin{example}
For $g(z)=\cos(3z)+2\cos z=\cos z\,(4\cos^2 z-1)$, all zeros are real because they satisfy $\cos z=0$ or $\cos z=\pm 1/2$. The positive frequencies $1$ and $3$ are rationally dependent, and the highest-frequency amplitude $1$ is smaller than $2$.

A Lee--Yang example with a constant term is obtained as follows.
The polynomial
    $$
    P(z_1,z_2)=16\bigl(1 + z_1^2 z_2^2\bigr) - 8\bigl(z_1 + z_2 + z_1^2 z_2 + z_1 z_2^2\bigr) + (z_1 - z_2)^2
    $$
is Lee-Yang, see \cite[Example~1.2]{AV2024}. Choose $z_1=e^{iz}$ and $z_2=e^{i\pi z}$. Let
    \begin{align*}
    f(z)=&e^{-(\pi+1)iz}P(e^{iz},e^{i\pi z})\\
    =&\left(16(e^{(\pi+1)iz}+e^{-(\pi+1)iz})-8(e^{iz}+e^{-iz}+e^{\pi iz}+e^{-\pi iz})+e^{(\pi-1)iz}+e^{-(\pi-1)iz}-2\right)\\
    =&32\cos((\pi+1)z)-16\cos(\pi z)-16\cos z+2\cos((\pi-1)z)-2.
    \end{align*}
The Lee--Yang property gives only real zeros. Here the term $-2$ has frequency zero, and the positive frequencies already give $16+16+2>32$.
\end{example}

\subsection{Criteria for exponential sums with only real simple zeros}

The location and multiplicity of zeros of exponential sums are central to many classical and modern problems, especially Problem \ref{prob:simple-real-zeros}: Whether exponential sums can have exclusively real and simple zeros. The purpose of this subsection is to formulate and prove criteria for exponential sums which have only simple real zeros.

\begin{theorem}\label{simple.theorem}
Suppose that $n\in\N^+$ such that $n\geq 2$ and $f$ is an exponential sum such that $f\in\E_H$. If
    $$
    |H_n|>\sum_{j=1}^{n-1}|H_j|,
    $$
then every zero of $f$ is simple and real.
\end{theorem}

\begin{proof}
Theorem \ref{RealZero.theorem} guarantees that every zero of $f$ is real. In the following, we proceed to prove that every zero of $f$ is simple. Assume that $\gamma_1 \neq 0$. Then
    $$
    f(z)=e^{-i\gamma_nz}\Phi\left(e^{i\gamma_1z},e^{i\gamma_1z},e^{i(\gamma_2-\gamma_1)z},
    e^{i(\gamma_2-\gamma_1)z},\ldots,e^{i(\gamma_n-\gamma_{n-1})z},e^{i(\gamma_n-\gamma_{n-1})z}\right),
    $$
where $\Phi(z_{1,1},z_{1,2},\ldots,z_{n,1},z_{n,2})\in\mathbb{A}_{2n}$ is given by
    \begin{align*}
    \Phi(z_{1,1},z_{1,2},\ldots,z_{n,1},z_{n,2})=&\sum_{j=1}^{n-1} H_j\left(\prod_{k=j+1}^n z_{k,1}\right)\left(\prod_{k=1}^j z_{k,1}\right)\left(\prod_{k=1}^j z_{k,2}\right)\\
    &+H_n\left(\prod_{k=1}^n z_{k,1}\right)\left(\prod_{k=1}^n z_{k,2}\right)+
    \sum_{j=1}^{n-1}\overline{H}_j\prod_{k=j+1}^n z_{k,2}+\overline{H}_n\\
    =&z_{1,1}Q_1(z_{1,2},\ldots,z_{n,1},z_{n,2})+Q_2(z_{1,2},\ldots,z_{n,1},z_{n,2}),
    \end{align*}
where $Q_1,Q_2\in\mathbb{A}_{2n-1}$ satisfying
    $$
    Q_1(z_{1,2},\ldots,z_{n,1},z_{n,2})=\sum_{j=1}^{n-1} H_j\left(\prod_{k=j+1}^n z_{k,1}\right)\left(\prod_{k=2}^j z_{k,1}\right)\left(\prod_{k=1}^j z_{k,2}\right)
    +H_n\left(\prod_{k=2}^n z_{k,1}\right)\left(\prod_{k=1}^n z_{k,2}\right)
    $$
and
    $$
    Q_2(z_{1,2},\ldots,z_{n,1},z_{n,2})=\sum_{j=1}^{n-1}\overline{H}_j\prod_{k=j+1}^n z_{k,2}+\overline{H}_n.
    $$
In the $2n-1$ variables other than $z_{1,1}$, we have $Q_1=Q_2^\dagger$. Since $|H_n|>\sum_{j=1}^{n-1}|H_j|$, choose $R>1$ such that $\sum_{j=1}^{n-1}|H_j|R^{n-j}<|H_n|$. Then $|Q_2|\geq |H_n|-\sum_{j=1}^{n-1}|H_j|R^{n-j}>0$ whenever all coordinates have modulus at most $R$. It follows that $r(Q_2)>1$. \hyperref[thm:ruelle]{Ruelle's theorem} now gives the Lee--Yang property of $\Phi$, with adjoint $Q_2$ relative to $z_{1,1}$.
We conclude that $\Phi$ has no multiple zeros in $\mathbb{T}^{2n}$ according to Theorem \ref{2.4.theorem}. Using Lemma \ref{AV.lemma}, we have that $f$ has no multiple zeros, since all the directions in the displayed substitution are strictly positive.

Assume that $\gamma_1 = 0$. The substitution fixes $z_{1,1}=z_{1,2}=1$. In the remaining $2n-2$ variables the displayed formula for $\Phi$ becomes $z_{2,1}Q_2^\dagger+Q_2$, where the dagger now refers to the variables other than $z_{2,1}$. The same estimate gives $r(Q_2)>1$. \hyperref[thm:ruelle]{Ruelle's theorem} and Theorem~\ref{2.4.theorem} again exclude multiple torus zeros, and the remaining directions $\gamma_j-\gamma_{j-1}$, $2\leq j\leq n$, are strictly positive. Thus Lemma~\ref{AV.lemma} gives the assertion.
\end{proof}

In order to describe the zero set of exponential sums, let us recall the definition of Delone set. A set $A\subset\R^n$ is called a \emph{Delone set} if it is uniformly discrete and relatively dense.
Recall that $A$ is \emph{uniformly discrete} if there exists $r > 0$ such that
$|x-y|\geq r$ for every pair of distinct points $x,y\in A$, and \emph{relatively dense} if there
exists $R >0$ such that the balls of radius $R$ around points of $A$ cover $\R^n$ :
    $$
    \bigcup_{x\in A}B(x,R)=\R^n,
    $$
where $B(x,R)$ is the ball of radius $R$ around $x$, see, e.g. \cite[Definition 1.2]{AKKV2025}. For example, $\Z$ is a Delone set in $\R$. 

\begin{theorem}
Suppose that $n\in\N^+$ such that $n\geq 2$ and $f$ is an exponential sum such that $f\in\E_H$.
Denote $\varphi_n=\arg H_n$. If
    $$
    |H_n|>\sum_{j=1}^{n-1}|H_j|,
    $$
then $f$ has only one zero in the interval $I_k=\left(\frac{-\varphi_n+k\pi}{\gamma_n}, \frac{-\varphi_n+\pi+k\pi}{\gamma_n}\right)$ for each $k\in\Z$.
Moreover, the zero set of $f$ is a Delone set.
\end{theorem}

\begin{proof}
If \(n=2\) and \(\gamma_1=0\), the zero equation is $\cos(\gamma_2z+\varphi_2)=-\operatorname{Re}(H_1)/|H_2|\in(-1,1)$. It has one real solution in each $I_k$, and this periodic set of zeros is Delone. We assume that either \(n\ge 3\), or \(n=2\) and \(\gamma_1\neq 0\) in the following. Let us denote $T=f-G$, where
    $
    G(z)=H_ne^{i\gamma_nz}+\overline{H_n}e^{-i\gamma_nz}.
    $
It is obvious that $G$ and $f$ are both real exponential sums. Let
$H_j=r_je^{i\varphi_j}$, where $r_j>0$ and $0\leq \varphi_j< 2\pi$ for $j=1,\ldots,n$. The zeros of
$G(z)$ are
    $$
    z_k=\frac{-2\varphi_n+\pi+2k\pi}{2\gamma_n}
    $$
for $k\in\Z$. In addition, every zero of $G$ is simple. Let
    $$
    R_k:=\bigg\{(x,y):~\frac{-\varphi_n+k\pi}{\gamma_n}\leq x\leq \frac{-\varphi_n+\pi+k\pi}{\gamma_n},~|y|\leq \max\bigg\{\frac{\ln 2}{\gamma_n-\gamma_{n-1}}, \frac{\ln 2}{\gamma_{n-1}}\bigg\} ~\bigg\}.
    $$
In the following, we proceed to estimate $|T|$ and $|G|$ on the boundary of $R_k$. For each fix $k\in\Z$,
    \begin{align*}    
    &\bigg|T\left(\frac{-\varphi_n+k\pi}{\gamma_n}+iy\right)\bigg|
    \leq\sum_{j=1}^{n-1}r_j\left|e^{i\frac{\gamma_n\varphi_j-\gamma_j\varphi_n+k\pi\gamma_j}{\gamma_n}-\gamma_jy}
    +e^{-i\frac{\gamma_n\varphi_j-\gamma_j\varphi_n+k\pi\gamma_j}{\gamma_n}+\gamma_jy}\right|\\
    \leq&\sum_{j=1}^{n-1}r_j\left(e^{-\gamma_jy}+e^{\gamma_jy}\right)
    \leq\sum_{j=1}^{n-1}r_j\left(e^{-\gamma_ny}+e^{\gamma_ny}\right)
    <r_n\left(e^{-\gamma_ny}+e^{\gamma_ny}\right),
    \end{align*}
and
    $$
    \bigg|G\left(\frac{-\varphi_n+k\pi}{\gamma_n}+iy\right)\bigg|=\big|r_n\left(e^{k\pi i-\gamma_ny}+e^{-k\pi i+\gamma_ny}\right)\big|
    =r_n(e^{\gamma_ny}+e^{-\gamma_ny}).
    $$
It is obvious that $|T(z)|<|G(z)|$ when $z=\frac{-\varphi_n+k\pi}{\gamma_n}+iy$ for each $k\in\Z$ and every $y\in\R$.
Similarly, we can prove that $|T(z)|<|G(z)|$ when $z=\frac{-\varphi_n+\pi+k\pi}{\gamma_n}+iy$ for each $k\in\Z$ and every $y\in\R$.
Further, let us set $y_0= \max\big\{\frac{\ln 2}{\gamma_n-\gamma_{n-1}}, \frac{\ln 2}{\gamma_{n-1}}\big\}$.
Then for $x\in\R$, we obtain
    \begin{align*}
    |T\left(x+iy_0\right)|&\leq\sum_{j=1}^{n-1}\big|H_je^{ix\gamma_j-\gamma_jy_0}
    +\overline{H_j}e^{-ix\gamma_j+\gamma_jy_0}\big|
    \leq \sum_{j=1}^{n-1}|H_j|(e^{\gamma_jy_0}+e^{-\gamma_jy_0})\\
    &\leq \sum_{j=1}^{n-1}|H_j|(e^{\gamma_{n-1}y_0}+e^{-\gamma_{n-1}y_0})
    <\sum_{j=1}^{n-1}|H_j|(e^{\gamma_{n-1}y_0}+1)<|H_n|(e^{\gamma_{n-1}y_0}+1),
    \end{align*}
and
    $$
    |G(x+iy_0)|=\big|H_ne^{i\gamma_nx-\gamma_ny_0}+
    \overline{H_n}e^{-i\gamma_nx+\gamma_ny_0}\big|\geq |H_n|(e^{\gamma_ny_0}-1)
    \geq |H_n|(e^{y_0\gamma_{n-1}}+1).
    $$
The last inequality uses $e^{(\gamma_n-\gamma_{n-1})y_0}\geq2$ and $e^{\gamma_{n-1}y_0}\geq2$. Thus $|T(z)|<|G(z)|$ on the upper edge, and conjugation gives the same inequality on the lower edge.
Denote the boundary of $R_k$ by $\partial R_k$. For $z\in \partial R_k$, we know that
    $
    |G(z)|> |T(z)|.
    $
Hence, the number of zeros of $G$ and $f$ are the same in each domain $R_k\setminus\partial R_k$ by
Rouch\'e's theorem, counting multiplicities. Moreover, $G$ has only one zero in each $R_k\setminus\partial R_k$. We deduce that $f$ has only one zero in each $R_k\setminus\partial R_k$.
Since $|G(z)|>|T(z)|$ for every $z\in \partial R_k$, it follows that $f$ has no zeros for $z\in \partial R_k$.
Thus, $f$ has only one zero in each $R_k$. According to Theorem \ref{RealZero.theorem}, we see that $f$ has only real zeros. Hence, we proved our first assertion.

For the unique zero $x_k\in I_k$, the equation $f(x_k)=0$ gives $|\cos(\gamma_nx_k+\varphi_n)|\leq\rho$, where $\rho=\sum_{j=1}^{n-1}|H_j|/|H_n|<1$. Thus $x_k$ is at distance at least $\delta=\arccos(\rho)/\gamma_n>0$ from each endpoint of $I_k$. In particular, $x_{k+1}-x_k\geq2\delta$, so the zero set is uniformly discrete. Since each $I_k$ has length $\pi/\gamma_n$ and contains a zero, the zero set is relatively dense. Hence it is a Delone set.
\end{proof}

According to Theorems~\ref{RealZero.theorem} and~\ref{simple.theorem}, we can easily obtain the following corollary.
Let us state it as follows.

\begin{corollary}\label{simple.coro}
Suppose that $n\geq 1$ and $f\in\E$ is of the form
    $$
    f(z)=\sum_{j=0}^n r_j\cos(\gamma_jz+\varphi_j),
    $$
where $r_j\in\R^+\setminus\{0\}$ and $\varphi_j\in\R$ for $j=0,1,\ldots,n$ such that $0\leq \gamma_0<\gamma_1<\cdots<\gamma_n$. If
    \begin{equation}\label{rn.eq}
    r_n\geq \sum_{j=0}^{n-1}r_j,
    \end{equation}
then every zero of $f$ is real, and of multiplicity at most two. In particular, if
the equality in \eqref{rn.eq} does not hold, then $f$ has only simple real zeros.
\end{corollary}

\begin{proof}
By Theorem~\ref{RealZero.theorem}, all zeros of $f$ are real, and by Theorem~\ref{simple.theorem} they are simple if the inequality in \eqref{rn.eq} is strict.
The positive-frequency terms of $f'$ have amplitudes $\gamma_j r_j$, and
\[
    \gamma_n r_n\geq \gamma_n\sum_{j=0}^{n-1}r_j
    >\sum_{j=0}^{n-1}\gamma_j r_j.
\]
Thus all zeros of $f'$ are simple by Theorem~\ref{simple.theorem} when at least two frequencies remain, and directly when $f'$ is a single sine term. Hence every zero of $f$ has multiplicity at most two.
\end{proof}

In \cite[Lemma~2]{OU} Olevskii and Ulanovskii proved that an entire function
    $$
    p_\varepsilon(z)=\sin(\pi z)+\varepsilon\sin z
    $$
has only real simple zeros, where $\varepsilon\in\R$ such that $0<|\varepsilon|\leq 1/2$.
Corollary \ref{simple.coro} generalized \cite[Lemma~2]{OU}. In fact, we have
$p_\varepsilon(z)$ has only real simple zeros provided $|\varepsilon|<1$, where $\varepsilon\in\R$.

\begin{example}\label{except.exa}
Suppose that $f(z)=\left(e^{\sqrt{2}iz}+e^{-\sqrt{2}iz}\right)-\left(e^{iz}+e^{-iz}\right)=2\cos\left(\sqrt{2}z\right)-2\cos z$. It is easy to see that $z=0$ is a zero of $f$ with multiplicity 2. For any $z_0\in\C\setminus\{0\}$, we claim that $f'(z_0)\neq 0$ when $f(z_0)=0$. Otherwise, we assume that $z_0\in\C\setminus\{0\}$ is a zero of $f$ and $f'$, and we found that
    \begin{equation}\label{exam.eq}
    \left\{
    \begin{aligned}
    \cos(z_0)&=\cos\left(\sqrt{2}z_0\right)\\
    \sin(z_0)&=\sqrt{2}\sin\left(\sqrt{2}z_0\right)
    \end{aligned}
    \right.
    \end{equation}
hold simultaneously. The first equation gives $\sin^2 z_0=\sin^2(\sqrt{2}z_0)$, while the second gives $\sin^2 z_0=2\sin^2(\sqrt{2}z_0)$. Thus both sines vanish, so $z_0\in\pi\Z$ and $\sqrt{2}z_0\in\pi\Z$. The irrationality of $\sqrt{2}$ forces $z_0=0$. Hence all other zeros are simple.
\end{example}

This example leads us to consider whether all but finitely many zeros of $f$ in Corollary \ref{simple.coro} are simple when
the equality in \eqref{rn.eq} holds. We solve this problem as follows.

\begin{theorem}\label{multi.theorem}
Let $n\geq 1$, and let $f$ be of the form
    $$
    f(z)=\sum_{j=0}^n r_j\cos(\gamma_jz+\varphi_j),
    $$
where $r_j\in\R^+\setminus\{0\}$ and $\varphi_j\in\R$ for $j=0,1,\ldots,n$ such that $0\leq \gamma_0<\gamma_1<\cdots<\gamma_n$. Suppose that the equality in \eqref{rn.eq} holds.
Moreover, if
    $$
    \dim_{\Q}\operatorname{span}_{\Q}\{\gamma_0,\ldots,\gamma_n\}\geq 2,
    $$
then every zero of $f$ is simple except for at most one exceptional point. In particular, the exceptional point exists if and only if there exists $\eta\in\{0,\pi\}$ such that the system
    $$
    \left\{
    \begin{aligned}
    \gamma_n z + \varphi_n &= \eta \qquad\pmod{2\pi} \\
    \gamma_j z + \varphi_j &= \eta + \pi ~\pmod{2\pi} \qquad (0\le j \le n-1)
    \end{aligned}
    \right.
    $$
has a real solution.
\end{theorem}

\begin{proof}
By Corollary~\ref{simple.coro}, any multiple zero $z_k$ of $f$ is real and has multiplicity two. Then
    \begin{equation}\label{ff'.eq}
    \left\{
    \begin{aligned}
    r_n\cos(\gamma_nz_k+\varphi_n)&=-\sum_{j=0}^{n-1}r_j\cos(\gamma_jz_k+\varphi_j)\\
    r_n\sin(\gamma_nz_k+\varphi_n)&=-\sum_{j=0}^{n-1}\frac{\gamma_j}{\gamma_n}r_j\sin(\gamma_jz_k+\varphi_j).
    \end{aligned}
    \right.
    \end{equation}
By Minkowski's inequality \cite[p.~189]{Bullen} and \eqref{ff'.eq}, we have
    \begin{align*}
    \left(\sum_{j=0}^{n-1}r_j\right)^2=r_n^2&=\left(\sum_{j=0}^{n-1}r_j\cos(\gamma_jz_k+\varphi_j)\right)^2
+\left(\sum_{j=0}^{n-1}\frac{\gamma_j}{\gamma_n}r_j\sin(\gamma_jz_k+\varphi_j)\right)^2\\
&\leq\left(\sum_{j=0}^{n-1}r_j\sqrt{\cos^2(\gamma_jz_k+\varphi_j)+\frac{\gamma_j^2}{\gamma_n^2}\sin^2(\gamma_jz_k+\varphi_j) } \right)^2\\
&\leq\left(\sum_{j=0}^{n-1}r_j\right)^2.
    \end{align*}
Both inequalities are equalities. Since $r_j>0$ and $\gamma_j/\gamma_n<1$ for $j<n$, the last inequality forces $\sin(\gamma_jz_k+\varphi_j)=0$ for each $j<n$. The second equation in \eqref{ff'.eq} then gives $\sin(\gamma_nz_k+\varphi_n)=0$. Thus $\gamma_j z_k+\varphi_j=t_{j,k}\pi$ with $t_{j,k}\in\Z$, including $j=n$. Suppose there are two distinct multiple zeros $z_1,z_2$. We discuss two cases.

\textbf{Case 1.} If $\gamma_0=0$, then $\gamma_j(z_1-z_2)=(t_{j,1}-t_{j,2})\pi$ for $j=1,\ldots,n$. Denote $\gamma=\pi/(z_1-z_2)\ne0$. Each positive frequency is an integer multiple of $\gamma$, and the zero frequency does not change the span. Hence $\dim_{\Q}\operatorname{span}_{\Q}\{\gamma_0,\ldots,\gamma_n\}=1$, a contradiction.

\textbf{Case 2.} If $\gamma_0>0$, subtraction gives $\gamma_j(z_1-z_2)=(t_{j,1}-t_{j,2})\pi$ for $j=0,\ldots,n$. The same argument gives a one-dimensional span, again a contradiction.

Therefore every zero of $f$ is simple except for at most one exceptional point. In \eqref{ff'.eq}, the first equation forces the low-frequency cosines all to equal the negative of the highest-frequency cosine. Hence, at any multiple zero, the congruences in the statement hold for some $\eta\in\{0,\pi\}$. Conversely, any real solution of these congruences satisfies \eqref{ff'.eq} because $r_n=\sum_{j=0}^{n-1}r_j$, so it is a double zero.
\end{proof}

The following example shows that the rank hypothesis is needed for the bound on the number of multiple zeros.

\begin{example}
Suppose that $f=2\cos(3\pi z)-\cos(2\pi z)-\cos(\pi z)$. Obviously, $z_k=2k$ are zeros of $f$ of multiplicity 2 for $k\in\Z$. Hence, $f$ has infinitely many zeros of multiplicity 2.
\end{example}

\section{Proof of Theorem \ref{one.theorem}}\label{sec:main-proof}

By Lemma~\ref{ER.lemma} and \eqref{H.eq}, write $f(z)=e^{\alpha z+\beta}g(z)$, where
    $$
    g(z)=b_0+\sum_{j=1}^s\left(H_je^{i\gamma_jz}+\overline{H_j}e^{-i\gamma_jz}\right),
    $$
with $b_0\in\R$, all $H_j\ne0$, and $0<\gamma_1<\cdots<\gamma_s$. Let $d=\dim_\Q\operatorname{span}_\Q\{w_2-w_1,\ldots,w_m-w_1\}$. Each difference of two frequencies of $f$ belongs to the $\Q$-span of $i\gamma_1,\ldots,i\gamma_s$. Conversely, $2i\gamma_j$ is the difference of the two frequencies in the $j$th pair. Hence
    $$
    d=\dim_\Q\operatorname{span}_\Q\{\gamma_1,\ldots,\gamma_s\}\leq s.
    $$
The hypothesis gives $m\leq 2d$, so $s\geq1$.

\medskip

\textbf{Case 1}. If $b_0\ne0$, there are $m=2s+1$ terms. This contradicts $m\leq 2d\leq 2s$.

\medskip

\textbf{Case 2}. If $b_0=0$, then $m=2s\leq 2d\leq 2s$. Thus $d=s$ and $\gamma_1,\ldots,\gamma_s$ are linearly independent over $\Q$.
If $s=1$, at any zero $z_0$ of $g$ we have $g'(z_0)=2i\gamma_1H_1e^{i\gamma_1z_0}\ne0$.

Now suppose $s\geq2$. By Theorem~\ref{independ.theorem},
    $$
    |H_s|\geq\sum_{j=1}^{s-1}|H_j|.
    $$
In the strict case Theorem~\ref{simple.theorem} gives only simple zeros. In the equality case write each conjugate pair as $2|H_j|\cos(\gamma_jz+\arg H_j)$. Theorem~\ref{multi.theorem} gives at most one multiple zero, since $d=s\geq2$, and Corollary~\ref{simple.coro} shows that its multiplicity is exactly two.
The factor $e^{\alpha z+\beta}$ preserves all zero multiplicities. Hence $f$ and $f'$ have at most one common zero, and any such zero is a double zero of $f$.

\bigskip
\noindent
\emph{Z.-T.~Wen}\\
\textsc{Shantou University, Department of Mathematics,\\
Daxue Road No.~243, Shantou 515063, China}\\
\texttt{Email:[zhtwen@stu.edu.cn]}

\medskip
\noindent
\emph{Q.-Y. Yao}\\
\textsc{Shantou University, Department of Mathematics,\\
Daxue Road No.~243, Shantou 515063, China}\\
\texttt{Email:[22qyyao@stu.edu.cn]}

\vspace{1cm}
\end{document}